\documentclass[11pt]{amsart}
\usepackage[T1]{fontenc}
\usepackage{lmodern}
\usepackage[utf8]{inputenc}
\usepackage{amsmath,amssymb,amsthm}
\usepackage[a4paper,hmargin=2.8cm,vmargin=2.9cm]{geometry}
\usepackage{microtype}
\usepackage{tikz}
\usepackage{booktabs}
\usepackage{enumitem}
\usepackage[hidelinks]{hyperref}
\hypersetup{pdftitle={Total cut complexes of circular and M\"obius ladders}}

\setlist{itemsep=1pt,topsep=3pt}
\setlist[enumerate,1]{label=\textup{(\alph*)}}
\numberwithin{equation}{section}

\theoremstyle{plain}
\newtheorem{theorem}{Theorem}[section]
\newtheorem{lemma}[theorem]{Lemma}
\newtheorem{proposition}[theorem]{Proposition}
\newtheorem{corollary}[theorem]{Corollary}
\newtheorem{question}[theorem]{Question}
\theoremstyle{definition}
\newtheorem{definition}[theorem]{Definition}
\theoremstyle{remark}
\newtheorem{remark}[theorem]{Remark}

\newcommand{\Hr}{\widetilde{H}}
\newcommand{\sm}{\setminus}
\newcommand{\G}[2]{G^{#1}_{#2}}
\newcommand{\Tot}{\Delta^{\mathrm{tot}}}
\newcommand{\cA}{\mathcal{A}}
\newcommand{\cB}{\mathcal{B}}
\newcommand{\cD}{\mathcal{D}}
\newcommand{\cP}{\mathcal{P}}
\newcommand{\cQ}{\mathcal{Q}}
\newcommand{\cR}{\mathcal{R}}
\newcommand{\Gpar}{G^{\parallel}}
\newcommand{\Gx}{G^{\times}}
\DeclareMathOperator{\st}{st}

\tikzset{edg/.style={black,line width=0.6pt}, lad/.style={black!30,line width=0.5pt}, ind/.style={black,line width=1.1pt}}
\newcommand{\Vb}[2]{\fill (#1,#2) circle (2.1pt);}
\newcommand{\Vw}[2]{\filldraw[fill=white,draw=black] (#1,#2) circle (2.1pt);}
\newcommand{\Vg}[2]{\fill[black!40] (#1,#2) circle (2.1pt);}
\newcommand{\Vgw}[2]{\filldraw[fill=white,draw=black!40] (#1,#2) circle (2.1pt);}
\newcommand{\Cl}[2]{\node[below,font=\scriptsize] at (#1,-0.2) {$#2$};}
\newcommand{\Clg}[2]{\node[below,font=\scriptsize,black!50] at (#1,-0.2) {$#2$};}
\newcommand{\figCL}{%
\begin{tikzpicture}[baseline=(current bounding box.center)]
\draw[edg] (0.000,0.000)--(0.000,0.620) (0.620,0.000)--(0.620,0.620) (1.240,0.000)--(1.240,0.620) (1.860,0.000)--(1.860,0.620) (2.480,0.000)--(2.480,0.620) (3.100,0.000)--(3.100,0.620) (0.000,0.000)--(0.620,0.000) (0.000,0.620)--(0.620,0.620) (0.620,0.000)--(1.240,0.000) (0.620,0.620)--(1.240,0.620) (1.240,0.000)--(1.860,0.000) (1.240,0.620)--(1.860,0.620) (1.860,0.000)--(2.480,0.000) (1.860,0.620)--(2.480,0.620) (2.480,0.000)--(3.100,0.000) (2.480,0.620)--(3.100,0.620) (3.100,0.000)--(3.720,0.000) (3.100,0.620)--(3.720,0.620);
\draw[edg,black!35,densely dotted] (3.720,0.000)--(3.720,0.620);
\Vw{0.000}{0.000}
\Vb{0.000}{0.620}
\Vb{0.620}{0.000}
\Vw{0.620}{0.620}
\Vw{1.240}{0.000}
\Vb{1.240}{0.620}
\Vb{1.860}{0.000}
\Vw{1.860}{0.620}
\Vw{2.480}{0.000}
\Vb{2.480}{0.620}
\Vb{3.100}{0.000}
\Vw{3.100}{0.620}
\Vgw{3.720}{0.000}
\Vg{3.720}{0.620}
\Cl{0.000}{0}
\Cl{0.620}{1}
\Cl{1.240}{2}
\Cl{1.860}{3}
\Cl{2.480}{4}
\Cl{3.100}{5}
\Clg{3.720}{0}
\end{tikzpicture}}
\newcommand{\figM}{%
\begin{tikzpicture}[baseline=(current bounding box.center)]
\draw[edg] (0.000,0.000)--(0.000,0.620) (0.620,0.000)--(0.620,0.620) (1.240,0.000)--(1.240,0.620) (1.860,0.000)--(1.860,0.620) (2.480,0.000)--(2.480,0.620) (3.100,0.000)--(3.100,0.620) (0.000,0.000)--(0.620,0.000) (0.000,0.620)--(0.620,0.620) (0.620,0.000)--(1.240,0.000) (0.620,0.620)--(1.240,0.620) (1.240,0.000)--(1.860,0.000) (1.240,0.620)--(1.860,0.620) (1.860,0.000)--(2.480,0.000) (1.860,0.620)--(2.480,0.620) (2.480,0.000)--(3.100,0.000) (2.480,0.620)--(3.100,0.620) (3.100,0.000)--(3.720,0.620) (3.100,0.620)--(3.720,0.000);
\draw[edg,black!35,densely dotted] (3.720,0.000)--(3.720,0.620);
\Vw{0.000}{0.000}
\Vb{0.000}{0.620}
\Vb{0.620}{0.000}
\Vw{0.620}{0.620}
\Vw{1.240}{0.000}
\Vb{1.240}{0.620}
\Vb{1.860}{0.000}
\Vw{1.860}{0.620}
\Vw{2.480}{0.000}
\Vb{2.480}{0.620}
\Vb{3.100}{0.000}
\Vw{3.100}{0.620}
\Vgw{3.720}{0.000}
\Vg{3.720}{0.620}
\Cl{0.000}{0}
\Cl{0.620}{1}
\Cl{1.240}{2}
\Cl{1.860}{3}
\Cl{2.480}{4}
\Cl{3.100}{5}
\Clg{3.720}{0}
\end{tikzpicture}}
\newcommand{\figRemG}{%
\begin{tikzpicture}[baseline=(current bounding box.center)]
\draw[edg] (0.000,0.000)--(0.000,0.620) (0.620,0.000)--(0.620,0.620) (1.240,0.000)--(1.240,0.620) (1.860,0.000)--(1.860,0.620) (2.480,0.000)--(2.480,0.620) (0.000,0.000)--(0.620,0.000) (0.000,0.620)--(0.620,0.620) (0.620,0.000)--(1.240,0.000) (0.620,0.620)--(1.240,0.620) (1.240,0.000)--(1.860,0.000) (1.240,0.620)--(1.860,0.620) (1.860,0.000)--(2.480,0.000) (1.860,0.620)--(2.480,0.620) (2.480,0.000)--(3.100,0.000) (2.480,0.620)--(3.100,0.620);
\draw[edg,black!35,densely dotted] (3.100,0.000)--(3.100,0.620);
\Vb{0.000}{0.000}
\Vb{0.000}{0.620}
\Vb{0.620}{0.000}
\Vb{0.620}{0.620}
\Vb{1.240}{0.000}
\Vb{1.240}{0.620}
\Vb{1.860}{0.000}
\Vb{1.860}{0.620}
\Vb{2.480}{0.000}
\Vb{2.480}{0.620}
\Vg{3.100}{0}\Vg{3.100}{0.620}
\node[below=1pt,font=\small] at (0.000,0.000) {$a$};
\node[above=1pt,font=\small] at (0.000,0.620) {$b$};
\node[below=1pt,font=\small] at (0.620,0.000) {$p$};
\node[above=1pt,font=\small] at (0.620,0.620) {$q$};
\node[below=1pt,font=\small] at (2.480,0.000) {$x$};
\node[above=1pt,font=\small] at (2.480,0.620) {$y$};
\node[below=1pt,font=\small,black!50] at (3.100,0.000) {$a$};
\node[above=1pt,font=\small,black!50] at (3.100,0.620) {$b$};
\end{tikzpicture}}
\newcommand{\figRemPar}{%
\begin{tikzpicture}[baseline=(current bounding box.center)]
\draw[edg] (0.000,0.000)--(0.000,0.620) (0.620,0.000)--(0.620,0.620) (1.240,0.000)--(1.240,0.620) (1.860,0.000)--(1.860,0.620) (0.000,0.000)--(0.620,0.000) (0.000,0.620)--(0.620,0.620) (0.620,0.000)--(1.240,0.000) (0.620,0.620)--(1.240,0.620) (1.240,0.000)--(1.860,0.000) (1.240,0.620)--(1.860,0.620) (1.860,0.000)--(2.480,0.000) (1.860,0.620)--(2.480,0.620);
\draw[edg,black!35,densely dotted] (2.480,0.000)--(2.480,0.620);
\Vb{0.000}{0.000}
\Vb{0.000}{0.620}
\Vb{0.620}{0.000}
\Vb{0.620}{0.620}
\Vb{1.240}{0.000}
\Vb{1.240}{0.620}
\Vb{1.860}{0.000}
\Vb{1.860}{0.620}
\Vg{2.480}{0}\Vg{2.480}{0.620}
\node[below=1pt,font=\small] at (0.000,0.000) {$p$};
\node[above=1pt,font=\small] at (0.000,0.620) {$q$};
\node[below=1pt,font=\small] at (1.860,0.000) {$x$};
\node[above=1pt,font=\small] at (1.860,0.620) {$y$};
\node[below=1pt,font=\small,black!50] at (2.480,0.000) {$p$};
\node[above=1pt,font=\small,black!50] at (2.480,0.620) {$q$};
\end{tikzpicture}}
\newcommand{\figRemX}{%
\begin{tikzpicture}[baseline=(current bounding box.center)]
\draw[edg] (0.000,0.000)--(0.000,0.620) (0.620,0.000)--(0.620,0.620) (1.240,0.000)--(1.240,0.620) (1.860,0.000)--(1.860,0.620) (0.000,0.000)--(0.620,0.000) (0.000,0.620)--(0.620,0.620) (0.620,0.000)--(1.240,0.000) (0.620,0.620)--(1.240,0.620) (1.240,0.000)--(1.860,0.000) (1.240,0.620)--(1.860,0.620) (1.860,0.000)--(2.480,0.620) (1.860,0.620)--(2.480,0.000);
\draw[edg,black!35,densely dotted] (2.480,0.000)--(2.480,0.620);
\Vb{0.000}{0.000}
\Vb{0.000}{0.620}
\Vb{0.620}{0.000}
\Vb{0.620}{0.620}
\Vb{1.240}{0.000}
\Vb{1.240}{0.620}
\Vb{1.860}{0.000}
\Vb{1.860}{0.620}
\Vg{2.480}{0}\Vg{2.480}{0.620}
\node[below=1pt,font=\small] at (0.000,0.000) {$p$};
\node[above=1pt,font=\small] at (0.000,0.620) {$q$};
\node[below=1pt,font=\small] at (1.860,0.000) {$x$};
\node[above=1pt,font=\small] at (1.860,0.620) {$y$};
\node[below=1pt,font=\small,black!50] at (2.480,0.000) {$p$};
\node[above=1pt,font=\small,black!50] at (2.480,0.620) {$q$};
\end{tikzpicture}}
\newcommand{\figExcH}{%
\begin{tikzpicture}[baseline=(current bounding box.center)]
\draw[lad] (0.000,0.000)--(0.000,0.620) (0.620,0.000)--(0.620,0.620) (1.240,0.000)--(1.240,0.620) (1.860,0.000)--(1.860,0.620) (2.480,0.000)--(2.480,0.620) (0.000,0.000)--(0.620,0.000) (0.000,0.620)--(0.620,0.620) (0.620,0.000)--(1.240,0.000) (0.620,0.620)--(1.240,0.620) (1.240,0.000)--(1.860,0.000) (1.240,0.620)--(1.860,0.620) (1.860,0.000)--(2.480,0.000) (1.860,0.620)--(2.480,0.620);
\draw[ind] (0.620,0.000)--(0.620,0.620) (1.860,0.000)--(1.860,0.620) (0.000,0.000)--(0.620,0.000) (0.620,0.620)--(1.240,0.620) (1.240,0.620)--(1.860,0.620) (1.860,0.000)--(2.480,0.000);
\Vb{0.000}{0.000}
\Vw{0.000}{0.620}
\Vb{0.620}{0.000}
\Vb{0.620}{0.620}
\Vw{1.240}{0.000}
\Vb{1.240}{0.620}
\Vb{1.860}{0.000}
\Vb{1.860}{0.620}
\Vb{2.480}{0.000}
\Vw{2.480}{0.620}
\Cl{0.000}{1}
\Cl{0.620}{2}
\Cl{1.240}{3}
\Cl{1.860}{4}
\Cl{2.480}{5}
\node[left=2pt,font=\small] at (0.000,0.000) {$w_1$};
\node[above=1pt,font=\small] at (1.240,0.620) {$w_2$};
\node[right=2pt,font=\small] at (2.480,0.000) {$w_3$};
\end{tikzpicture}}
\newcommand{\figExcPath}{%
\begin{tikzpicture}[baseline=(current bounding box.center)]
\draw[lad] (0.000,0)--(0.000,0.620) (0.900,0)--(0.900,0.620) (1.800,0)--(1.800,0.620) (0,0.620)--(0.9,0) (0,0)--(0.9,0.620) (0.9,0.620)--(1.8,0) (0.9,0)--(1.8,0.620);
\draw[ind] (0,0)--(0.9,0.620)--(1.8,0);
\draw[densely dashed,thick] (0,0) to[bend right=35] (1.8,0);
\Vb{0}{0}\Vw{0}{0.620}\Vb{0.9}{0.620}\Vw{0.9}{0}\Vb{1.8}{0}\Vw{1.8}{0.620}
\node[below,font=\scriptsize] at (0.000,-0.40) {$1$};
\node[below,font=\scriptsize] at (0.900,-0.40) {$3$};
\node[below,font=\scriptsize] at (1.800,-0.40) {$5$};
\node[left=2pt,font=\small] at (0,0) {$w_1$};
\node[above=1pt,font=\small] at (0.9,0.620) {$w_2$};
\node[right=2pt,font=\small] at (1.8,0) {$w_3$};
\end{tikzpicture}}

\begin{document}

\title[Total cut complexes of circular and M\"obius ladders]{Total cut complexes of circular\\ and M\"obius ladders}

\author{Anshu Agarwal, Biplab Basak,  Utkarsh Dubey, and Debolina Ghosh}

 \address{Department of Mathematics, Indian Institute of Technology Delhi, New Delhi, 110016, India}
\email{\url{maz228084@maths.iitd.ac.in} (A. Agarwal), \url{biplab@iitd.ac.in} (B. Basak), \url{mt6221045@iitd.ac.in} (U. Dubey), \url{maz258290@maths.iitd.ac.in} (D.Ghosh)}

\date{\today}

\begin{abstract}
The total $k$-cut complex $\Tot_k(G)$ of a graph $G$ is the simplicial complex whose facets are the complements of the independent sets of $k$ vertices. We determine its homotopy type for the circular ladders $CL_n$ and the M\"obius ladders $M_{2n}$, for all $n$ and $k$. Whenever the complex is not void, it is homotopy equivalent to a wedge of spheres of dimension $2n-2k$, and the number of spheres is an explicit sum of binomial coefficients that depends only on $n$, on $k$ and on whether the ladder is bipartite. The proof is an induction on the number of columns. Deleting one column of a ladder leaves a $2\times(n-1)$ grid, which can be closed up in two ways, into a circular ladder and into a M\"obius ladder, and the induction step uses both. The difference between the two families comes from paths in the grid with alternating colours, which a seam edge closes into odd cycles. As a consequence, $\Tot_k$ of these graphs is not Cohen--Macaulay for $2\le k\le\alpha$, where $\alpha$ is the independence number.
\end{abstract}


\maketitle

\section{Introduction}\label{sec:intro}

Let $G$ be a finite simple graph with vertex set $V$, and let $k\ge 1$. The \emph{total $k$-cut complex} $\Tot_k(G)$ is the simplicial complex on $V$ whose facets are the sets $V\sm S$, where $S$ runs through the independent sets of $k$ vertices of $G$. In other words, a set $\sigma\subseteq V$ is a face of $\Tot_k(G)$ if and only if $V\sm\sigma$ contains an independent set with $k$ elements. Total cut complexes were introduced by Bayer, Denker, Jeli\'c Milutinovi\'c, Rowlands, Sundaram and Xue~\cite{BDJRSX-total}, who write $\Delta^t_k(G)$, together with the cut complexes $\Delta_k(G)$, whose facets are the complements of the sets of $k$ vertices that induce disconnected subgraphs~\cite{BDJRSX-cut}. For $k=2$ the two complexes coincide. The complex $\Delta_2(G)$ is the Alexander dual of the clique complex of $G$, and the theorems of Fr\"oberg~\cite{Froberg} and of Eagon and Reiner~\cite{EagonReiner} show that it is shellable if and only if $G$ is chordal; see~\cite[Section~1]{BDJRSX-cut}. Total cut complexes and cut complexes are two ways of extending $\Delta_2$ to larger $k$, and one asks how their topology reflects the structure of the graph.

The homotopy types of total cut complexes are known for several families of graphs. Bayer et al.~\cite{BDJRSX-total} showed that $\Tot_k(G)$ is vertex decomposable for every chordal graph $G$ and that $\Tot_k(C_n)\simeq S^{n-2k}$ for $n\ge 2k\ge 4$, and they treated complete bipartite graphs and, for $k=2$, the prisms $K_n\times K_2$ and the grid graphs. Chandrakar, Hazra, Rout and Singh~\cite{CHRS} proved that $\Tot_k(G_{2\times n})\simeq\bigvee_{\binom{n-1}{k-1}}S^{2n-2k}$ for the $2\times n$ grid and $2\le k\le n$, as conjectured by Bayer et al., and determined $\Tot_3$ of the $3\times n$ grid. Shen, Song, Yu, Zhou and Zhuang studied the total cut complexes of squared cycles~\cite{SSYZZ-sq} and their relation to neighbourhood complexes~\cite{SSYZZ}; among other things they determined $\Tot_{n-1}(CL_n)$~\cite[Theorem~4.5]{SSYZZ}. Chauhan, Shukla and Vinayak~\cite{CSV-tot} determined $\Tot_2$ of the powers of cycles and of the products $K_m\square P_n$ and $K_m\square C_n$, and Carnero Bravo~\cite{CarneroBravo} studied total cut complexes together with their Alexander duals and computed them for complete multipartite graphs and for powers of cycles with sufficiently many vertices.

In this paper we determine all total cut complexes of the two families of cubic graphs that are obtained by closing a $2\times n$ grid into a ring: the \emph{circular ladders} $CL_n=C_n\square K_2$ and the \emph{M\"obius ladders} $M_{2n}$. Agarwal and Basak~\cite{AgarwalBasak} determined the homotopy types of the independence complexes and the perfect matching complexes of these graphs, and suggested studying further complexes associated with them, the total cut complex among them~\cite[Problem~26]{AgarwalBasak}.

\subsection{Main result}

\begin{figure}[ht]
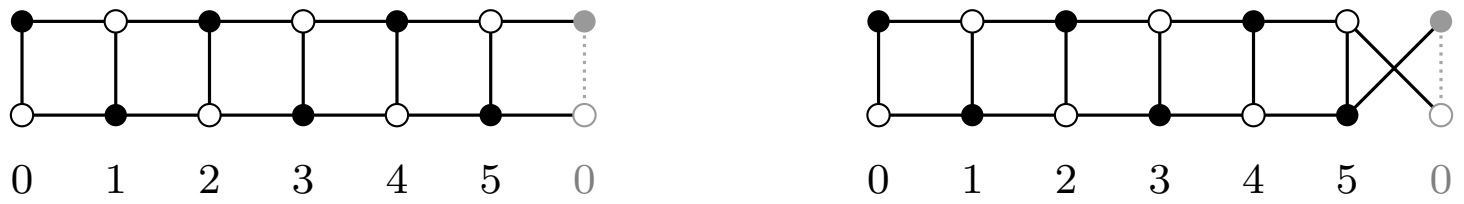

\centering
\figCL\qquad\qquad\figM
\caption{The circular ladder $CL_6=\G 06$ and the M\"obius ladder $M_{12}=\G 16$. Row $0$ is at the bottom, and column $0$ is drawn again in grey on the right, to show the two seam edges. The vertices of colour $1$ are black. For $CL_6$ the colouring is proper. For $M_{12}$ the two seam edges, and no other edges, join vertices of the same colour.}
\label{fig:ladders}
\end{figure}

Let $n\ge 2$ and $t\in\{0,1\}$. The graph $\G tn$ has the $2n$ vertices $(i,\varepsilon)$ with $i\in\{0,\dots,n-1\}$ and $\varepsilon\in\{0,1\}$. Its edges are the \emph{rungs} $(i,0)(i,1)$, the \emph{rails} $(i,\varepsilon)(i+1,\varepsilon)$ for $0\le i\le n-2$, and the two \emph{seam edges} $(n-1,\varepsilon)(0,\varepsilon+t)$, where the second coordinate is read modulo $2$. Thus $\G 0n$ is the circular ladder $CL_n$ and $\G 1n$ is the M\"obius ladder $M_{2n}$; see Figure~\ref{fig:ladders}. We put
\[
\mu\in\{0,1\},\qquad \mu\equiv n+t\pmod 2 .
\]
The graph $\G tn$ is bipartite if and only if $\mu=0$ (Lemma~\ref{lem:colours}). So $CL_n$ is bipartite exactly when $n$ is even, and $M_{2n}$ exactly when $n$ is odd. For integers $n\ge 1$, $r\ge 0$ and $\nu\in\{0,1\}$ let
\begin{equation}\label{eq:b}
b_\nu(n,r)=2\sum_{\substack{0\le j\le 2r-\nu\\ j\equiv\nu\ (\mathrm{mod}\ 2)}}\binom nj\;-\;\sum_{j=0}^{r}\binom nj .
\end{equation}
We write $\bigvee_mS^d$ for a wedge of $m$ spheres of dimension $d$. For $m=0$ it is a point, and for $d=0$ it is a set of $m+1$ points.

\begin{theorem}\label{thm:total}
Let $n\ge 2$, $t\in\{0,1\}$ and $G=\G tn$. The independence number of $G$ is $n-\mu$, and
\[
\Tot_k(G)\simeq\bigvee_{b_\mu(n,\,n-k)}S^{2n-2k}\qquad\text{for } 1\le k\le n-\mu .
\]
For $k>n-\mu$ the complex $\Tot_k(G)$ is void. For $1\le k\le n-\mu$ the number $b_\mu(n,n-k)$ is positive.
\end{theorem}

Table~\ref{tab:numbers} lists the numbers of spheres for $3\le n\le 7$.

\begin{table}[ht]
\centering\small
\begin{tabular}{lcccccccc}
\toprule
& $k=1$ & $k=2$ & $k=3$ & $k=4$ & $k=5$ & $k=6$ & $k=7$ & bipartite\\\midrule
$CL_3$ & $1$ & $2$ & & & & & & no\\
$M_6$ & $1$ & $4$ & $1$ & & & & & yes\\
$CL_4$ & $1$ & $5$ & $9$ & $1$ & & & & yes\\
$M_8$ & $1$ & $5$ & $3$ & & & & & no\\
$CL_5$ & $1$ & $6$ & $14$ & $4$ & & & & no\\
$M_{10}$ & $1$ & $6$ & $16$ & $16$ & $1$ & & & yes\\
$CL_6$ & $1$ & $7$ & $22$ & $40$ & $25$ & $1$ & & yes\\
$M_{12}$ & $1$ & $7$ & $22$ & $30$ & $5$ & & & no\\
$CL_7$ & $1$ & $8$ & $29$ & $62$ & $55$ & $6$ & & no\\
$M_{14}$ & $1$ & $8$ & $29$ & $64$ & $85$ & $36$ & $1$ & yes\\
\bottomrule
\end{tabular}
\medskip
\caption{The number $b_\mu(n,n-k)$ of spheres in $\Tot_k(\G tn)$; the spheres have dimension $2n-2k$. An empty entry means that the complex is void. For each $n$ the two rows first differ at the least $k$ with $k>n/2$ (Remark~\ref{rem:b0b1}).}
\label{tab:numbers}
\end{table}

We add some comments on the theorem.

\smallskip\noindent\emph{Dimensions.} The complex $\Tot_k(G)$ on $2n$ vertices is pure of dimension $2n-k-1$, so for $k\ge 2$ the spheres in Theorem~\ref{thm:total} lie strictly below the top dimension. Since their number is never zero, Reisner's criterion gives the following consequence, which we prove in Section~\ref{sec:proof}.

\begin{corollary}\label{cor:notCM}
Let $n\ge 2$ and $2\le k\le n-\mu$. Then $\Tot_k(\G tn)$ is not Cohen--Macaulay over any field. In particular, it is not shellable.
\end{corollary}

\smallskip\noindent\emph{Bipartite and non-bipartite ladders.} For each $n$ exactly one of $CL_n$ and $M_{2n}$ is bipartite, and Theorem~\ref{thm:total} distinguishes the two graphs only through this property. With $r=n-k$ we have $b_0(n,r)-b_1(n,r)=2\binom{n-1}{2r}$ (Remark~\ref{rem:b0b1}). Hence $\Tot_k(CL_n)\simeq\Tot_k(M_{2n})$ for $k\le n/2$, while for $n/2<k\le n-1$ the bipartite ladder has $2\binom{n-1}{2n-2k}$ more spheres than the other one. The spheres have the same dimension $2n-2k$ as for the grid $G_{2\times n}$~\cite{CHRS}; closing the grid into a ring changes only their number.

\smallskip\noindent\emph{Earlier work.} The cases $k=1$ and, for bipartite ladders, $k=n$ are elementary. For $k=2$ we have $\Tot_2=\Delta_2$. For $n\ge 4$ the ladders are connected, triangle-free and not trees, so the theorem of Bayer et al.\ on $\Delta_2$ of triangle-free graphs~\cite[Theorem~6.4]{BDJRSX-cut} gives $\Delta_2(\G tn)\simeq\bigvee_{n+1}S^{2n-4}$, in accordance with $b_\mu(n,n-2)=n+1$ for $n\ge 4$. For circular ladders the case $k=2$ is also contained in the result of Chauhan, Shukla and Vinayak on $K_m\square C_n$~\cite[Theorem~1.5]{CSV-tot}, and the case $k=n-1$ is due to Shen, Song, Yu, Zhou and Zhuang~\cite[Theorem~4.5]{SSYZZ}. All other cases are new, to our knowledge.

\subsection{Outline of the proof}\label{sec:outline}

Let $a$ and $b$ be the two vertices of column $0$ of $G=\G tn$. They are adjacent, so every independent set misses one of them. This makes $\Tot_k(G)$ the union of the closed stars of $a$ and $b$, and hence the suspension of their intersection. Chandrakar, Hazra, Rout and Singh~\cite{CHRS} use the same observation for the grid, inside the deletion of a vertex of the last column. On a ladder it applies to the whole complex.

Deleting $a$ and $b$ leaves a $2\times(n-1)$ grid $H$, and the intersection of the two stars can be described entirely by independent sets of $H$. There are two ways of closing $H$ into a ladder with $n-1$ columns: one gives $\G t{n-1}$, the other $\G{1-t}{n-1}$. We show that
\[
\Tot_k(\G tn)\ \simeq\ \Tot_{k-1}\big(\G{1-t}{n-1}\big)\ \vee\ \Sigma^2\cP ,
\]
where $\cP$ is the complex $\Tot_k(\G t{n-1})$ together with $2\binom{n-1}{2n-2k-1}$ additional simplices of dimension $2n-2k-2$ if $\G tn$ is bipartite, and $\cP=\Tot_k(\G t{n-1})$ otherwise (Proposition~\ref{prop:exceptional2}). The additional simplices come from paths in $H$ with alternating colours that a seam edge closes into odd cycles. The induction on $n$ therefore passes back and forth between circular and M\"obius ladders, and the numbers $b_\nu(n,r)$ satisfy the corresponding recursion (Lemma~\ref{lem:recursion}). The tools are elementary homotopy theory and the independence numbers of paths and cycles.

Section~\ref{sec:prelim} collects background. Section~\ref{sec:base} determines the independence number of a ladder and treats the cases $k=1$, $k=n-1$ and $k=n$ directly. Section~\ref{sec:remove} removes column $0$, and Section~\ref{sec:exceptional} determines the complex $\cP$. Section~\ref{sec:proof} completes the induction, and Section~\ref{sec:final} contains further remarks.

\section{Preliminaries}\label{sec:prelim}

\subsection{Graphs and independent sets}

All graphs are finite and simple. For a graph $\Gamma$ and $S\subseteq V(\Gamma)$, we write $\Gamma[S]$ for the induced subgraph on $S$ and $\Gamma-S$ for $\Gamma[V(\Gamma)\sm S]$. The neighbourhood of a vertex $v$ is $N(v)$, and $N[v]=N(v)\cup\{v\}$. For vertices $u\ne w$, the graph $\Gamma+uw$ is obtained from $\Gamma$ by adding the edge $uw$ if it is not already present. We write $P_m$ and $C_m$ for the path and the cycle with $m$ vertices. A set of vertices is \emph{independent} if it contains no edge. For $F\subseteq V(\Gamma)$ let $\alpha_\Gamma(F)$ be the largest size of an independent set of $\Gamma$ contained in $F$, and let $\alpha(\Gamma)=\alpha_\Gamma(V(\Gamma))$. Thus
\[
\Tot_k(\Gamma)=\{\sigma\subseteq V(\Gamma):\ \alpha_\Gamma(V(\Gamma)\sm\sigma)\ge k\}.
\]
This is a simplicial complex, since $\alpha_\Gamma(V(\Gamma)\sm\tau)\ge\alpha_\Gamma(V(\Gamma)\sm\sigma)$ for $\tau\subseteq\sigma$. It is pure of dimension $|V(\Gamma)|-k-1$, and it is void if and only if $k>\alpha(\Gamma)$.

\begin{lemma}\label{lem:indep}
Let $\Gamma$ be a graph, and write $\alpha(F)$ for $\alpha_\Gamma(F)$.
\begin{enumerate}
\item We have $\alpha(P_m)=\lceil m/2\rceil$, and $\alpha(C_m)=\lfloor m/2\rfloor$ for $m\ge 3$. If $\Gamma$ is the disjoint union of graphs $\Gamma_1,\dots,\Gamma_c$, then $\alpha(\Gamma)=\sum_i\alpha(\Gamma_i)$, and a set $I$ is a maximum independent set of $\Gamma$ if and only if $I\cap V(\Gamma_i)$ is a maximum independent set of $\Gamma_i$ for every $i$.
\item An end vertex of $P_m$ lies in every maximum independent set of $P_m$ if and only if $m$ is odd.
\item If $u$ and $w$ are non-adjacent vertices, then $\alpha(\Gamma)-1\le\alpha(\Gamma+uw)\le\alpha(\Gamma)$, and $\alpha(\Gamma+uw)=\alpha(\Gamma)-1$ if and only if every maximum independent set of $\Gamma$ contains both $u$ and $w$.
\item If $v\in F$ has at most one neighbour in $F$, then $\alpha(F)=1+\alpha(F\sm N[v])$.
\end{enumerate}
\end{lemma}

\begin{proof}
(a) Number the vertices of $P_m$ as $1,\dots,m$ along the path. The odd vertices form an independent set with $\lceil m/2\rceil$ elements, and the $\lceil m/2\rceil$ sets $\{1,2\},\{3,4\},\dots$ cover the path and contain at most one element of any independent set. In $C_m$, the set $\{1,3,\dots,2\lfloor m/2\rfloor-1\}$ is independent; and if $I$ is independent, the sets $\{i,i+1\}$ with $i\in I$, indices modulo $m$, are pairwise disjoint, so $2|I|\le m$. The statement on disjoint unions holds because independence can be tested in each component separately.

(b) Let $m=2l+1$ and let $I$ be a maximum independent set, so that $|I|=l+1$. The $l+1$ sets $\{1\},\{2,3\},\dots,\{2l,2l+1\}$ cover the path, so $I$ contains exactly one element of each. Hence $1\in I$, so $2\notin I$, so $3\in I$, and so on; thus $I=\{1,3,\dots,m\}$ contains both end vertices. If $m$ is even, the maximum independent sets $\{2,4,\dots,m\}$ and $\{1,3,\dots,m-1\}$ miss the end vertices $1$ and $m$, respectively.

(c) Independent sets of $\Gamma+uw$ are independent in $\Gamma$. A maximum independent set of $\Gamma$ that misses $u$ or $w$ is independent in $\Gamma+uw$; if there is none, no maximum independent set of $\Gamma$ is independent in $\Gamma+uw$. Removing $u$ from a maximum independent set of $\Gamma$ gives an independent set of $\Gamma+uw$.

(d) Let $I\subseteq F$ be a maximum independent set of $\Gamma[F]$. If $v\notin I$, then $I$ contains a neighbour $w$ of $v$, which is the only neighbour of $v$ in $F$, and $(I\sm\{w\})\cup\{v\}$ is also a maximum independent set. So we may assume that $v\in I$, and then $I\sm\{v\}$ is an independent subset of $F\sm N[v]$. Conversely, if $J\subseteq F\sm N[v]$ is independent, then so is $J\cup\{v\}$.
\end{proof}

\subsection{Ladders and their colouring}\label{sec:ladders}

The first coordinate of a vertex $(i,\varepsilon)$ of $\G tn$ is its \emph{column}, and the second is its \emph{row}. For $n=2$ we have $\G 02=C_4$ and $\G 12=K_4$, and for $n\ge 3$ the graphs $\G tn$ are cubic. The \emph{$2\times m$ grid} $G_{2\times m}$ has the vertices $(i,\varepsilon)$ with $1\le i\le m$ and $\varepsilon\in\{0,1\}$, the rungs $(i,0)(i,1)$ and the rails $(i,\varepsilon)(i+1,\varepsilon)$ for $1\le i\le m-1$. In~\cite{AgarwalBasak} the circular ladder $CL_n$ is denoted $C_{2n}$.

The \emph{colour} of the vertex $(i,\varepsilon)$ of $\G tn$ is $(i+\varepsilon)\bmod 2$.

\begin{lemma}\label{lem:colours}
Let $n\ge 2$ and $G=\G tn$.
\begin{enumerate}
\item Every rung and every rail joins two vertices of different colours. For $0\le i\le n-2$, two vertices of different colours in the columns $i$ and $i+1$ are joined by a rail.
\item The two seam edges join vertices of different colours if $\mu=0$, and vertices of the same colour if $\mu=1$.
\item The graph $G$ is bipartite if and only if $\mu=0$.
\end{enumerate}
\end{lemma}

\begin{proof}
(a) A rung joins the colours $i$ and $i+1$, and a rail joins the colours $i+\varepsilon$ and $i+1+\varepsilon$, modulo $2$. Two vertices of different colours in the columns $i$ and $i+1$ lie in the same row, so they are joined by a rail.

(b) The seam edge $(n-1,\varepsilon)(0,\varepsilon+t)$ joins the colours $n-1+\varepsilon$ and $\varepsilon+t$, whose difference $n-1-t$ is congruent to $\mu+1$ modulo $2$.

(c) If $\mu=0$, the colouring is proper by (a) and (b). If $\mu=1$, the path $(0,0),(1,0),\dots,(n-1,0)$, followed by a seam edge to $(0,t)$ and, if $t=1$, by the rung to $(0,0)$, is a closed walk of odd length $n+t$.
\end{proof}

For $0\le i\le n-1$ we write $v^1_i$ and $v^0_i$ for the vertices of column $i$ of colour $1$ and of colour $0$, and $V^1$ and $V^0$ for the sets of all vertices of colour $1$ and of colour $0$.

\subsection{Simplicial complexes and homotopy types}\label{sec:homotopy}

A \emph{simplicial complex} $K$ on a finite set $V$ is a family of subsets of $V$, its \emph{faces}, that is closed under taking subsets. A face with $d+1$ elements has \emph{dimension} $d$, the maximal faces are the \emph{facets}, and $K$ is \emph{pure} if all facets have the same dimension. The \emph{void} complex has no faces; every other complex contains the empty face. A complex is \emph{non-empty} if it has a vertex. We do not distinguish between a complex and its geometric realisation. We write $\Hr_*$ for reduced homology.

A complex $K$ is a \emph{cone} with apex $v$ if $\{v\}\in K$ and $\sigma\cup\{v\}\in K$ for every $\sigma\in K$; cones are contractible. The \emph{closed star} of a vertex $v$ of $K$ is $\st_K(v)=\{\sigma\in K:\sigma\cup\{v\}\in K\}$, a cone with apex $v$. The \emph{join} of two complexes on disjoint vertex sets is $K*L=\{\sigma\cup\tau:\sigma\in K,\ \tau\in L\}$. The \emph{cone} $CK$ and the \emph{suspension} $\Sigma K$ are the joins of $K$ with one point and with two points, respectively. For a subcomplex $P$ of a complex $Q$, we write $Q\cup CP$ for $Q$ with a cone attached along $P$.

The following facts are standard. We include short proofs, or references to Hatcher's book~\cite{Hatcher}.

\begin{lemma}\label{lem:homotopy}
Let $K$ be a simplicial complex.
\begin{enumerate}
\item \textup{\cite[Propositions~0.16 and~0.17]{Hatcher}} If $L$ is a contractible subcomplex of $K$, then $K\simeq K/L$.
\item A connected graph with $v$ vertices and $f$ edges is homotopy equivalent to $\bigvee_{f-v+1}S^1$.
\item If $K=A\cup B$ with contractible subcomplexes $A$ and $B$ whose intersection is non-empty, then $K\simeq\Sigma(A\cap B)$.
\item If $K=Q\cup D$ with subcomplexes $Q$ and $D$ such that $D$ is contractible and $P=Q\cap D$ is non-empty, then $K\simeq Q\cup CP$, and $\Sigma(Q\cup CP)=\Sigma Q\cup C(\Sigma P)$.
\item \textup{\cite[Proposition~0.18]{Hatcher}} If $P$ is a non-empty subcomplex of $Q$ and the inclusion of $P$ into $Q$ is homotopic to a constant map, then $Q\cup CP\simeq Q\vee\Sigma P$.
\item Let $W$ be homotopy equivalent to a wedge of spheres of dimension $d\ge 1$, and let $U$ be homotopy equivalent to a CW complex of dimension less than $d$. Then every map from $U$ to $W$ is homotopic to a constant map.
\item Let $D\simeq\bigvee_mS^\delta$ with $\delta\ge 1$, and let $P$ be obtained from $D$ by adding $e$ simplices of dimension $\delta$ all of whose proper faces lie in $D$. Then $P\simeq\bigvee_{m+e}S^\delta$.
\item If $K\simeq\bigvee_mS^d$ with $d\ge 0$, then $\Sigma K\simeq\bigvee_mS^{d+1}$.
\end{enumerate}
\end{lemma}

\begin{proof}
(b) Contracting a spanning tree, which is allowed by (a), leaves one vertex with $f-v+1$ loops.

(c) By (a), $K\simeq K/A$. The inclusion of $B$ into $K$ induces a continuous bijection from $B/(A\cap B)$ to $K/A$, which is a homeomorphism because both spaces are compact Hausdorff. The complex $B\cup C(A\cap B)$ contains the contractible subcomplexes $C(A\cap B)$ and $B$. Collapsing the first gives $B/(A\cap B)$, and collapsing the second gives $C(A\cap B)/(A\cap B)$, which is homeomorphic to $\Sigma(A\cap B)$. By (a), both quotients are homotopy equivalent to $B\cup C(A\cap B)$.

(d) By (a), $K\simeq K/D$. As in (c), $K/D$ is homeomorphic to $Q/P$, and $Q/P\simeq Q\cup CP$ by (a), applied to the subcomplex $CP$ of $Q\cup CP$. For the equality, let $\omega$ be the cone point and let $S^0$ consist of the two suspension points. Joins distribute over unions and are associative and commutative, so $\Sigma(Q\cup CP)=(Q*S^0)\cup(P*\{\omega\}*S^0)=\Sigma Q\cup C(\Sigma P)$.

(e) The complex $Q\cup CP$ is obtained from $Q$ by attaching $CP$ along the inclusion of $P$, and $(CP,P)$ is a CW pair. If the inclusion is homotopic to the constant map with value $q_0$, then by~\cite[Proposition~0.18]{Hatcher} the complex $Q\cup CP$ is homotopy equivalent to $Q$ with $CP/P\cong\Sigma P$ attached at the point $q_0$, that is, to $Q\vee\Sigma P$.

(f) Let $W_0$ be a CW complex with one $0$-cell $w_0$ and all other cells of dimension $d$, so that $W_0$ is a wedge of $d$-spheres, and let $U_0$ be a CW complex of dimension less than $d$. Choose homotopy equivalences $\varphi\colon U_0\to U$ and $\rho\colon W\to W_0$ with homotopy inverses $\psi$ and $\rho'$. For a map $f\colon U\to W$, the map $\rho f\varphi$ is homotopic to a cellular map by the cellular approximation theorem~\cite[Theorem~4.8]{Hatcher}, and a cellular map sends $U_0$ into the $(d-1)$-skeleton $\{w_0\}$ of $W_0$. Hence $f\simeq\rho'(\rho f\varphi)\psi$ is homotopic to a constant map.

(g) Two of the added simplices meet in a face of $D$, since their proper faces lie in $D$. So $P$ is obtained from $D$ by attaching $e$ cells of dimension $\delta$ along the inclusions of the boundaries of the added simplices, which are spheres of dimension $\delta-1$. By (f), each of these inclusions is homotopic to a constant map, and since $D$ is path-connected we may take the same constant value for all of them. By~\cite[Proposition~0.18]{Hatcher}, $P\simeq D\vee\bigvee_eS^\delta\simeq\bigvee_{m+e}S^\delta$.

(h) Suspension preserves homotopy equivalences, so we may assume that $K=\bigvee_mS^d$. Let $d\ge 1$. The suspension of the wedge point is an arc in $\Sigma K$, and collapsing it gives the wedge of the $m$ spaces $\Sigma S^d\cong S^{d+1}$; apply (a). If $d=0$, then $K$ consists of $m+1$ points, and $\Sigma K$ is a connected graph with $m+3$ vertices and $2m+2$ edges; apply (b).
\end{proof}

\section{The independence number and the extreme cases}\label{sec:base}

In this section $G=\G tn$ with $n\ge 2$. We determine $\alpha(G)$ and treat the three values of $k$ that are not covered by the induction step.

\begin{lemma}\label{lem:alpha}
We have $\alpha(\G tn)=n-\mu$. If $\mu=0$, then $V^1$ and $V^0$ are the only independent sets with $n$ elements.
\end{lemma}

\begin{proof}
An independent set $I$ contains at most one vertex of each column, so $|I|\le n$. If $|I|=n$, then for $0\le i\le n-2$ the vertices of $I$ in the columns $i$ and $i+1$ have the same colour by Lemma~\ref{lem:colours}(a), so $I=V^1$ or $I=V^0$. If $\mu=0$, the colouring is proper, so $V^1$ and $V^0$ are independent. If $\mu=1$, each of $V^1$ and $V^0$ contains a seam edge by Lemma~\ref{lem:colours}(b), so $\alpha(G)\le n-1$; and the set $\{v^1_1,\dots,v^1_{n-1}\}$ is independent by Lemma~\ref{lem:colours}(a).
\end{proof}

\begin{lemma}\label{lem:base}
Let $n\ge 2$ and $G=\G tn$.
\begin{enumerate}
\item The complex $\Tot_1(G)$ is the boundary of the simplex on $V(G)$, a sphere of dimension $2n-2$.
\item If $\mu=0$, then $\Tot_n(G)$ is the disjoint union of the simplices on $V^1$ and on $V^0$, so $\Tot_n(G)\simeq S^0$.
\item If $\mu=0$, then $\Tot_{n-1}(G)\simeq\bigvee_{(n-1)^2}S^2$.
\end{enumerate}
These statements agree with Theorem~\ref{thm:total}, because $b_\mu(n,n-1)=1$, $b_0(n,0)=1$ and $b_0(n,1)=(n-1)^2$.
\end{lemma}

For $t=0$, part (c) is~\cite[Theorem~4.5]{SSYZZ} for even $n$, and the argument below is the one given there; it applies to all bipartite ladders.

\begin{proof}
(a) A set $\sigma$ is a face of $\Tot_1(G)$ if and only if $\sigma\ne V(G)$.

(b) By Lemma~\ref{lem:alpha}, $\sigma$ is a face of $\Tot_n(G)$ if and only if $V(G)\sm\sigma$ contains $V^1$ or $V^0$, that is, if and only if $\sigma\subseteq V^0$ or $\sigma\subseteq V^1$.

(c) An independent set $I$ with $n-1$ elements has one vertex in each column except one, say column $j$. Since $\mu=0$, two vertices of different colours in cyclically consecutive columns are always adjacent, by Lemma~\ref{lem:colours}(a) and~(b). Going through the columns $j+1,j+2,\dots,j-1$ we see that all vertices of $I$ have the same colour, so $I=V^1\sm\{v^1_j\}$ or $I=V^0\sm\{v^0_j\}$; and these sets are independent. Hence $\Tot_{n-1}(G)=K^1\cup K^0$, where $K^c=\{\sigma:|\sigma\cap V^c|\le 1\}$. The complex $K^1$ is a cone with apex any vertex of $V^0$, the complex $K^0$ is a cone with apex any vertex of $V^1$, and $K^1\cap K^0$ is the complete bipartite graph with parts $V^1$ and $V^0$, which has $2n$ vertices and $n^2$ edges. By Lemma~\ref{lem:homotopy}(c), (b) and~(h), $\Tot_{n-1}(G)\simeq\Sigma(K^1\cap K^0)\simeq\bigvee_{(n-1)^2}S^2$.

For the values of $b$: by~\eqref{eq:b}, $b_0(n,0)=2-1$ and $b_0(n,1)=2\big(1+\binom n2\big)-(1+n)=(n-1)^2$. Every $j\le n$ with $j\equiv\mu$ satisfies $j\le 2(n-1)-\mu$, so the first sum in $b_\mu(n,n-1)$ runs over all $j\equiv\mu$ and equals $2^{n-1}$, while the second sum equals $2^n-1$.
\end{proof}

\section{Removing a column}\label{sec:remove}

In this section and the next we carry out the induction step. We delete the two vertices of column $0$ and describe $\Tot_k(\G tn)$ by complexes on the remaining $2\times(n-1)$ grid (Proposition~\ref{prop:stars}). Two of these complexes are total cut complexes of ladders with $n-1$ columns, up to a correction that is determined in Section~\ref{sec:exceptional}.

\subsection{The setting}\label{sec:setting}

\begin{figure}[ht]
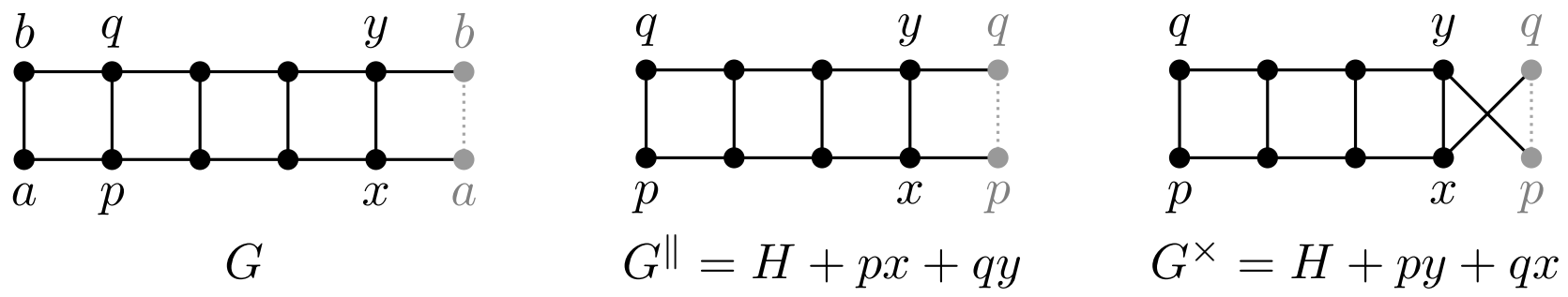

\centering
\begin{tabular}{c@{\hspace{2.2em}}c@{\hspace{2.2em}}c}
\figRemG & \figRemPar & \figRemX\\[4pt]
\small $G$ & \small $\Gpar=H+px+qy$ & \small $\Gx=H+py+qx$
\end{tabular}
\caption{Removing column $0$, drawn for $G=CL_5$, so that $t=0$. The grid $H$ consists of the columns $1,\dots,4$. As in Figure~\ref{fig:ladders}, the first column of each graph is drawn again in grey on the right. Here $\Gpar\cong CL_4$ and $\Gx\cong M_8$. For $t=1$ the labels $x$ and $y$ are exchanged, and then $\Gpar$ is a M\"obius ladder and $\Gx$ is a circular ladder.}
\label{fig:remove}
\end{figure}

Throughout this section and Section~\ref{sec:exceptional} we fix $n\ge 3$, $t\in\{0,1\}$ and $G=\G tn$, we put $L=n-1$, and we fix an integer $k$ with
\[
2\le k\le n-1,\qquad\text{and } k\le n-2 \text{ if } \mu=0 .
\]
The other values of $k$ are covered by Lemma~\ref{lem:base}. We put $r=n-k$; thus $r\ge 1$, and $r\ge 2$ if $\mu=0$. Let $a=(0,0)$ and $b=(0,1)$ be the vertices of column $0$, let $H=G-\{a,b\}$ be the subgraph induced on the columns $1,\dots,L$, which is a $2\times L$ grid, and put
\begin{gather*}
p=(1,0),\qquad q=(1,1),\qquad x=(L,t),\qquad y=(L,1-t),\\
\Gpar=H+px+qy,\qquad \Gx=H+py+qx ;
\end{gather*}
see Figure~\ref{fig:remove}. For $\sigma\subseteq V(H)$ let $F=V(H)\sm\sigma$, and consider the conditions
\[
\textup{(C1)}\ \ \alpha_H(F)\ge k,\qquad\textup{(C2)}\ \ \alpha_H(F\sm\{p,x\})\ge k-1,\qquad\textup{(C3)}\ \ \alpha_H(F\sm\{q,y\})\ge k-1.
\]
Each condition remains true when $\sigma$ is replaced by a subset, so the following are simplicial complexes on $V(H)$:
\[
\cR=\{\sigma:\textup{(C1)}\},\quad\cA=\{\sigma:\textup{(C2)}\},\quad\cB=\{\sigma:\textup{(C3)}\},\quad\cQ=\cA\cap\cB,\quad\cP=\cR\cap\cA\cap\cB .
\]
The complex $\cR$ is the total cut complex $\Tot_k(H)$ of the grid.

\begin{lemma}\label{lem:H}
\begin{enumerate}
\item $N(a)=\{b,p,x\}$ and $N(b)=\{a,q,y\}$.
\item The edges of $H$ are the pairs $v^1_iv^0_i$ for $1\le i\le L$, and the pairs $v^1_iv^0_{i+1}$ and $v^0_iv^1_{i+1}$ for $1\le i\le L-1$.
\item The map $(i,\varepsilon)\mapsto(i-1,\varepsilon)$ is an isomorphism from $\Gpar$ onto $\G tL$, and from $\Gx$ onto $\G{1-t}L$. Hence the parameter $\mu$ of $\Gpar$ is $1-\mu$, and that of $\Gx$ is $\mu$.
\item $p=v^1_1$ and $q=v^0_1$. If $\mu=0$, then $x=v^1_L$ and $y=v^0_L$; if $\mu=1$, then $x=v^0_L$ and $y=v^1_L$.
\end{enumerate}
\end{lemma}

\begin{proof}
(a) The vertex $a=(0,0)$ is adjacent to $b$ by a rung, to $p$ by a rail, and by a seam edge to the vertex $(n-1,\varepsilon)$ with $\varepsilon+t\equiv 0$, which is $x$. The same argument applies to $b$.

(b) This is Lemma~\ref{lem:colours}(a).

(c) The map sends the rungs and rails of $H$ onto those of $\G tL$. The seam edges $(L-1,\varepsilon)(0,\varepsilon+t)$ of $\G tL$ are the images of the pairs $(L,\varepsilon)(1,\varepsilon+t)$, which are $xp$ for $\varepsilon=t$ and $yq$ for $\varepsilon=1-t$. In the same way, the seam edges of $\G{1-t}L$ are the images of $yp$ and $xq$. Finally, $L+t\equiv\mu+1$ and $L+1-t\equiv\mu$ modulo $2$.

(d) The vertices $p=(1,0)$ and $q=(1,1)$ have the colours $1$ and $0$, and $x=(L,t)$ has the colour of $n-1+t$, which is $1-\mu$.
\end{proof}

\subsection{The two stars}

\begin{lemma}\label{lem:faces}
Let $\sigma\subseteq V(H)$. Then
\begin{enumerate}[label=\textup{(\roman*)}]
\item $\sigma\cup\{a,b\}\in\Tot_k(G)$ if and only if $\sigma\in\cR$;
\item $\sigma\cup\{b\}\in\Tot_k(G)$ if and only if $\sigma\in\cR\cup\cA$;
\item $\sigma\cup\{a\}\in\Tot_k(G)$ if and only if $\sigma\in\cR\cup\cB$;
\item $\sigma\in\Tot_k(G)$ if and only if $\sigma\in\cR\cup\cA\cup\cB$.
\end{enumerate}
\end{lemma}

\begin{proof}
Let $S\subseteq\{a,b\}$. The set $\sigma\cup S$ is a face of $\Tot_k(G)$ if and only if $E=F\cup(\{a,b\}\sm S)$ contains an independent $k$-set $I$ of $G$, and such a set does not contain both $a$ and $b$. An independent $k$-set $I\subseteq E$ with $a,b\notin I$ is an independent $k$-subset of $F$ in the induced subgraph $H$, and it exists if and only if (C1) holds. Now let $a\notin S$. If $I\subseteq E$ is an independent $k$-set of $G$ with $a\in I$, then $I\sm\{a\}$ is an independent $(k-1)$-subset of $F\sm\{p,x\}$ in $H$, by Lemma~\ref{lem:H}(a). Conversely, if $J\subseteq F\sm\{p,x\}$ is independent in $H$ and $|J|=k-1$, then $J\cup\{a\}$ is independent in $G$. So a set $I$ with $a\in I$ exists if and only if (C2) holds. In the same way, a set $I$ with $b\in I$ exists if and only if $b\notin S$ and (C3) holds. The four choices of $S$ give (i)--(iv).
\end{proof}

\begin{lemma}\label{lem:Pvertices}
The complex $\cP$ contains $\{v\}$ for every $v\in V(H)$. In particular, the complexes $\cP$, $\cQ$, $\cA$, $\cB$ and $\cR$ are non-empty.
\end{lemma}

\begin{proof}
By Lemma~\ref{lem:H}(b), the sets $Z^1=\{v^1_1,\dots,v^1_L\}$ and $Z^0=\{v^0_1,\dots,v^0_L\}$ are independent in $H$, and they have $L\ge k$ elements. Let $\sigma=\{v\}$, and let $Z$ be the one of $Z^1$ and $Z^0$ that does not contain $v$. Then $Z\subseteq F$, so (C1) holds. If $\mu=0$, then $p,x\in Z^1$ and $q,y\in Z^0$ by Lemma~\ref{lem:H}(d), so $Z^0\sm\{v\}\subseteq F\sm\{p,x\}$ and $Z^1\sm\{v\}\subseteq F\sm\{q,y\}$. If $\mu=1$, then $Z$ contains exactly one vertex of $\{p,x\}$ and exactly one vertex of $\{q,y\}$, so $Z\sm\{p,x\}$ and $Z\sm\{q,y\}$ are subsets of $F\sm\{p,x\}$ and of $F\sm\{q,y\}$ with $L-1$ elements. Since $L-1\ge k-1$, conditions (C2) and (C3) hold in both cases.
\end{proof}

\begin{proposition}\label{prop:stars}
Let $\st(a)$ and $\st(b)$ be the closed stars of $a$ and $b$ in $\Tot_k(G)$.
\begin{enumerate}
\item $\Tot_k(G)=\st(a)\cup\st(b)$.
\item The complex $Z=\st(a)\cap\st(b)$ equals $\cQ\cup(\langle a,b\rangle*\cR)$, where $\langle a,b\rangle*\cR=\{\sigma\cup S:\ \sigma\in\cR,\ S\subseteq\{a,b\}\}$; and $\cQ\cap(\langle a,b\rangle*\cR)=\cP$.
\item $\Tot_k(G)\simeq\Sigma Z\simeq\Sigma\cQ\cup C(\Sigma\cP)$.
\end{enumerate}
\end{proposition}

\begin{proof}
(a) Let $\tau\in\Tot_k(G)$ and let $I$ be an independent $k$-set disjoint from $\tau$. Since $a$ and $b$ are adjacent, $I$ misses one of them. If $a\notin I$, then $\tau\cup\{a\}\in\Tot_k(G)$, so $\tau\in\st(a)$; otherwise $\tau\in\st(b)$.

(b) Write $\tau=\sigma\cup S$ with $\sigma\subseteq V(H)$ and $S\subseteq\{a,b\}$. Then $\tau\in Z$ if and only if $\tau\cup\{a\}$ and $\tau\cup\{b\}$ are faces of $\Tot_k(G)$. If $S=\varnothing$, by Lemma~\ref{lem:faces}(ii) and~(iii) this holds if and only if $\sigma\in(\cR\cup\cB)\cap(\cR\cup\cA)=\cR\cup\cQ$. If $S\ne\varnothing$, one of the sets $\tau\cup\{a\}$ and $\tau\cup\{b\}$ equals $\sigma\cup\{a,b\}$ and contains the other, so $\tau\in Z$ if and only if $\sigma\in\cR$, by Lemma~\ref{lem:faces}(i). This proves the first claim. The faces of $\langle a,b\rangle*\cR$ contained in $V(H)$ are the faces of $\cR$, so $\cQ\cap(\langle a,b\rangle*\cR)=\cQ\cap\cR=\cP$.

(c) By Lemmas~\ref{lem:faces} and~\ref{lem:Pvertices}, $\{a\}$ and $\{b\}$ are faces of $\Tot_k(G)$, so $\st(a)$ and $\st(b)$ are cones. By (b) and Lemma~\ref{lem:Pvertices}, their intersection $Z$ contains $\cP$ and is non-empty, so $\Tot_k(G)\simeq\Sigma Z$ by (a) and Lemma~\ref{lem:homotopy}(c). The complex $\langle a,b\rangle*\cR$ is a cone with apex $a$. Hence $Z\simeq\cQ\cup C\cP$ by (b) and Lemma~\ref{lem:homotopy}(d), and therefore $\Sigma Z\simeq\Sigma(\cQ\cup C\cP)=\Sigma\cQ\cup C(\Sigma\cP)$.
\end{proof}

\begin{proposition}\label{prop:Q}
\begin{enumerate}
\item The complex $\cA$ is a cone with apex $p$, and $\cB$ is a cone with apex $q$.
\item $\cA\cup\cB=\Tot_{k-1}(\Gx)$.
\item $\Sigma\cQ\simeq\Tot_{k-1}(\Gx)$.
\item If Theorem~\ref{thm:total} holds for ladders with $n-1$ columns, then $\Sigma\cQ\simeq\bigvee_{b_\mu(n-1,r)}S^{2r}$.
\end{enumerate}
\end{proposition}

\begin{proof}
(a) Adding $p$ to $\sigma$ does not change the set $F\sm\{p,x\}$, and $\{p\}\in\cA$ by Lemma~\ref{lem:Pvertices}. The same argument applies to $\cB$ and $q$.

(b) Let $J\subseteq V(H)$ be independent in $H$. We claim that $J$ is independent in $\Gx$ if and only if $J\cap\{p,x\}=\varnothing$ or $J\cap\{q,y\}=\varnothing$. Each of the pairs $py$ and $qx$ meets both $\{p,x\}$ and $\{q,y\}$, which gives one direction. Conversely, if $J$ contains $u\in\{p,x\}$ and $w\in\{q,y\}$, then $uw$ is one of the pairs $pq$, $xy$, $py$ and $qx$; the first two are rungs of $H$, so $uw$ is $py$ or $qx$, an edge of $\Gx$. It follows that $F$ contains an independent $(k-1)$-set of $\Gx$ if and only if (C2) or (C3) holds.

(c) This follows from (a), (b) and Lemma~\ref{lem:homotopy}(c), since $\cA\cap\cB=\cQ$ is non-empty.

(d) By Lemma~\ref{lem:H}(c), $\Gx$ is isomorphic to $\G{1-t}{n-1}$ and has parameter $\mu$. Since $1\le k-1\le(n-1)-\mu$ and $(n-1)-(k-1)=r$, the theorem applies to $\Tot_{k-1}(\Gx)$.
\end{proof}

\begin{corollary}\label{cor:split}
Assume that Theorem~\ref{thm:total} holds for ladders with $n-1$ columns, and that $\Sigma\cP$ is homotopy equivalent to a CW complex of dimension at most $2r-1$. Then
\[
\Tot_k(G)\simeq\Tot_{k-1}(\Gx)\vee\Sigma^2\cP .
\]
\end{corollary}

\begin{proof}
By Proposition~\ref{prop:Q}(d), $\Sigma\cQ$ is a wedge of spheres of dimension $2r\ge 2$, so the inclusion of $\Sigma\cP$ into $\Sigma\cQ$ is homotopic to a constant map by Lemma~\ref{lem:homotopy}(f). By Proposition~\ref{prop:stars}(c) and Lemma~\ref{lem:homotopy}(e), $\Tot_k(G)\simeq\Sigma\cQ\vee\Sigma^2\cP$, and $\Sigma\cQ\simeq\Tot_{k-1}(\Gx)$ by Proposition~\ref{prop:Q}(c).
\end{proof}

\section{The complex \texorpdfstring{$\cP$}{P} and its exceptional faces}\label{sec:exceptional}

We keep the setting of Section~\ref{sec:setting}. By Corollary~\ref{cor:split}, it remains to determine the complex $\cP$. It contains a total cut complex of a ladder with $n-1$ columns.

\begin{lemma}\label{lem:Dsub}
Let $\cD=\Tot_k(\Gpar)$. Then $\cD\subseteq\cP$.
\end{lemma}

\begin{proof}
Let $\sigma\in\cD$, and let $I\subseteq F$ be an independent $k$-set of $\Gpar$. Then $I$ is independent in $H$, so (C1) holds. Since $px$ is an edge of $\Gpar$, the set $I$ contains at most one of $p$ and $x$, so $I\sm\{p,x\}$ shows that (C2) holds. Condition (C3) follows in the same way from the edge $qy$.
\end{proof}

\begin{figure}[ht]
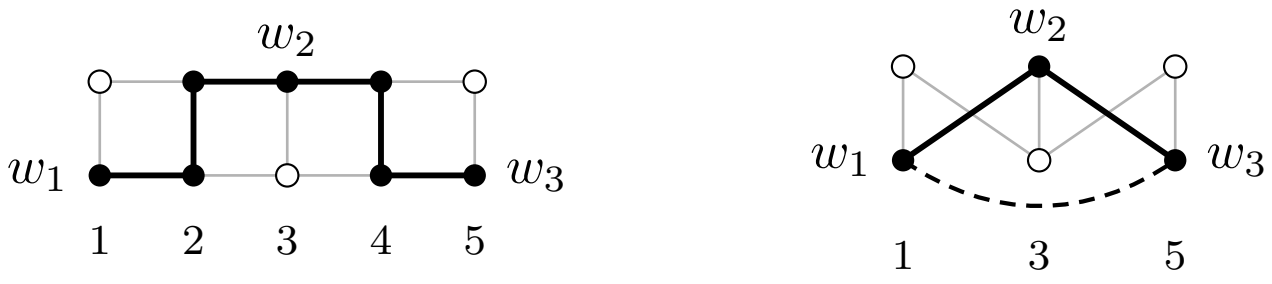

\centering
\begin{tabular}{c@{\hspace{3.5em}}c}
\figExcH & \figExcPath
\end{tabular}
\caption{An exceptional face for $G=CL_6$ and $k=4$, so that $L=5$, $r=2$ and $\mu=0$. Left: the grid $H$. The vertices of $F=V(H)\sm\sigma$ are black and the edges of $H[F]$ are thick, and $\sigma$ consists of the three white vertices. Right: after the two full columns have been removed, the vertices $w_1,w_2,w_3$ form a path in $H(1,3,5)$, and the edge $p(c)x(c)=w_1w_3$ of $H^\parallel(1,3,5)$, drawn dashed, closes it to a triangle.}
\label{fig:exceptional}
\end{figure}

The faces of $\cP$ that are not in $\cD$ are called \emph{exceptional}. We shall see that there are none if $\mu=1$, and that for $\mu=0$ they are simplices of a single dimension with a simple description (Proposition~\ref{prop:exceptional2} and Figure~\ref{fig:exceptional}). To find them, we remove full columns one at a time. This leads out of the class of grids, to the following graphs.

\subsection{Removing full columns}

\begin{definition}\label{def:Hc}
Let $c=(c_1<\dots<c_s)$ be a list of columns of $H$ with $s\ge 2$. The graph $H(c)$ has the vertices $v^1_{c_j}$ and $v^0_{c_j}$ for $1\le j\le s$; two of them are adjacent if they lie in the same column, or if they lie in columns $c_j$ and $c_{j+1}$ for some $j$ and have different colours. The \emph{corners} of $c$ are the vertices $p(c)=v^1_{c_1}$ and $q(c)=v^0_{c_1}$, the vertex $x(c)$ of column $c_s$ that has the colour of $p(c)$ if $\mu=0$ and the other colour if $\mu=1$, and the other vertex $y(c)$ of column $c_s$. We put $H^\parallel(c)=H(c)+p(c)x(c)+q(c)y(c)$.

Let $F\subseteq V(H(c))$, and let $p,q,x,y$ be the corners of $c$. The four \emph{numbers} of $(c,F)$ are
\[
\alpha_1=\alpha_{H(c)}(F),\quad\alpha_2=\alpha_{H(c)}(F\sm\{p,x\}),\quad\alpha_3=\alpha_{H(c)}(F\sm\{q,y\}),\quad\alpha_4=\alpha_{H^\parallel(c)}(F).
\]
For an integer $\kappa$, the pair $(c,F)$ is \emph{exceptional for $\kappa$} if $\alpha_1\ge\kappa$, $\alpha_2\ge\kappa-1$, $\alpha_3\ge\kappa-1$ and $\alpha_4\le\kappa-1$. A column $c_j$ is \emph{full} in $F$ if both of its vertices lie in $F$.
\end{definition}

\begin{lemma}\label{lem:Hc}
\begin{enumerate}
\item For $c=(1,\dots,L)$ we have $H(c)=H$ and $H^\parallel(c)=\Gpar$, and the corners of $c$ are $p,q,x,y$. Hence a set $\sigma\subseteq V(H)$ is an exceptional face if and only if the pair $\big((1,\dots,L),V(H)\sm\sigma\big)$ is exceptional for $k$.
\item If $(c,F)$ is exceptional for $\kappa$, then $\alpha_1=\kappa$ and $\alpha_4=\kappa-1$.
\item If $s\ge 3$, then $p(c)x(c)$ and $q(c)y(c)$ are not edges of $H(c)$.
\end{enumerate}
\end{lemma}

\begin{proof}
(a) This follows from Lemma~\ref{lem:H}(b) and~(d).

(b) Let $I\subseteq F$ be an independent set of $H(c)$. Since $p$ and $q$ are adjacent, $I$ does not contain both of the pairs $\{p,x\}$ and $\{q,y\}$; and if $I$ contains one of them, then deleting one of its two vertices from $I$ gives an independent set of $H^\parallel(c)$. Hence $\alpha_4\ge\alpha_1-1$, and so $\kappa-1\ge\alpha_4\ge\alpha_1-1\ge\kappa-1$.

(c) These pairs join the columns $c_1$ and $c_s$, which do not follow each other in the list $c$.
\end{proof}

\begin{lemma}\label{lem:contract}
Let $u$ and $v$ be adjacent vertices of a graph $\Gamma$ such that the sets $N_u=N(u)\sm\{v\}$ and $N_v=N(v)\sm\{u\}$ are disjoint. Let $\Gamma'$ be obtained from $\Gamma-\{u,v\}$ by joining every vertex of $N_u$ to every vertex of $N_v$, and call the pairs joined in this way that are not edges of $\Gamma$ the \emph{new edges}. Suppose that every independent set of $\Gamma-\{u,v\}$ contains both ends of at most one new edge. Then
\[
\alpha_\Gamma(F)=1+\alpha_{\Gamma'}(F\sm\{u,v\})\qquad\text{for every } F\subseteq V(\Gamma) \text{ with } u,v\in F .
\]
\end{lemma}

\begin{proof}
Put $F'=F\sm\{u,v\}$. For the inequality ``$\ge$'', let $J\subseteq F'$ be a maximum independent set of $\Gamma'$. It cannot meet both $N_u$ and $N_v$. If $J\cap N_u=\varnothing$, then $J\cup\{u\}$ is independent in $\Gamma$, and if $J\cap N_v=\varnothing$, then $J\cup\{v\}$ is. For the inequality ``$\le$'', let $I\subseteq F$ be a maximum independent set of $\Gamma[F]$. If $u\in I$, then $I\cap N_u=\varnothing$, so $I\sm\{u\}$ contains no new edge and is independent in $\Gamma'$; the same holds if $v\in I$. If $u,v\notin I$, then $I\subseteq F'$ contains both ends of at most one new edge, and deleting one end of it, if necessary, gives an independent set of $\Gamma'$ with at least $|I|-1$ elements.
\end{proof}

\begin{lemma}[removing a full column]\label{lem:removecol}
Let $c$ be a list with $s\ge 3$ columns, let $F\subseteq V(H(c))$, let $c_j$ be a column that is full in $F$, let $c'$ be the list $c$ without $c_j$, and let $F'=F\sm\{v^1_{c_j},v^0_{c_j}\}$. Then each of the four numbers of $(c',F')$ is one less than the corresponding number of $(c,F)$. Consequently, $(c',F')$ is exceptional for $\kappa-1$ if and only if $(c,F)$ is exceptional for $\kappa$.
\end{lemma}

\begin{proof}
Let $u=v^1_{c_j}$ and $v=v^0_{c_j}$, let $p,q,x,y$ and $p',q',x',y'$ be the corners of $c$ and of $c'$, and write $\alpha_i'$ for the numbers of $(c',F')$.

\emph{Corners.} If $1<j<s$, the corners do not change. If $j=1$, then $p'=v^1_{c_2}$, $q'=v^0_{c_2}$, $x'=x$ and $y'=y$. If $j=s$, then $p'=p$ and $q'=q$, and $x'$ and $y'$ are the vertices of column $c_{s-1}$ with the colours of $x$ and of $y$; thus in $H(c)$ the neighbour of $y$ in column $c_{s-1}$ is $x'$, and that of $x$ is $y'$.

\emph{Graphs.} Let $\Gamma$ be $H(c)$ or $H^\parallel(c)$, and let $\Gamma^-$ be the corresponding graph for $c'$. We check that $\Gamma^-$ is the graph $\Gamma'$ of Lemma~\ref{lem:contract} for the vertices $u$ and $v$.
\begin{itemize}
\item If $1<j<s$, then $N_u=\{v^0_{c_{j-1}},v^0_{c_{j+1}}\}$ and $N_v=\{v^1_{c_{j-1}},v^1_{c_{j+1}}\}$, both in $H(c)$ and in $H^\parallel(c)$. Joining them adds the rungs of the columns $c_{j-1}$ and $c_{j+1}$, which are already present, and the pairs $v^1_{c_{j-1}}v^0_{c_{j+1}}$ and $v^0_{c_{j-1}}v^1_{c_{j+1}}$, which are the edges of $H(c')$ between the columns $c_{j-1}$ and $c_{j+1}$, now adjacent in the list.
\item If $j=1$ and $\Gamma=H(c)$, then $N_u=\{v^0_{c_2}\}$ and $N_v=\{v^1_{c_2}\}$, and joining them adds only the rung of $c_2$, which is already present. The case $j=s$, $\Gamma=H(c)$ is symmetric.
\item If $j=1$ and $\Gamma=H^\parallel(c)$, then $u=p$, $v=q$, $N_u=\{v^0_{c_2},x\}$ and $N_v=\{v^1_{c_2},y\}$. Joining them adds the rungs of $c_2$ and $c_s$ and the pairs $v^1_{c_2}x=p'x'$ and $v^0_{c_2}y=q'y'$.
\item If $j=s$ and $\Gamma=H^\parallel(c)$, then $\{u,v\}=\{x,y\}$. The neighbours of $x$ other than $y$ are $y'$ and $p$, and those of $y$ other than $x$ are $x'$ and $q$. Joining them adds the rungs of $c_{s-1}$ and $c_1$ and the pairs $px'=p'x'$ and $qy'=q'y'$.
\end{itemize}
In each case $N_u$ and $N_v$ are disjoint, and all new edges join the same two columns. Since the two vertices of a column are adjacent, an independent set of $\Gamma-\{u,v\}$ contains both ends of at most one new edge. By Lemma~\ref{lem:contract}, for every set $F_0$ with $u,v\in F_0$,
\begin{equation}\label{eq:contract}
\alpha_{H(c)}(F_0)=1+\alpha_{H(c')}(F_0\sm\{u,v\}),\qquad\alpha_{H^\parallel(c)}(F_0)=1+\alpha_{H^\parallel(c')}(F_0\sm\{u,v\}).
\end{equation}

\emph{The four numbers.} For $F_0=F$, \eqref{eq:contract} gives $\alpha_1=1+\alpha_1'$ and $\alpha_4=1+\alpha_4'$. If $1<j<s$, we apply~\eqref{eq:contract} to $F\sm\{p,x\}$ and to $F\sm\{q,y\}$ and get $\alpha_2=1+\alpha_2'$ and $\alpha_3=1+\alpha_3'$. Now let $j\in\{1,s\}$. Then $H(c')$ is the subgraph of $H(c)$ induced on $V(H(c'))$, and we use Lemma~\ref{lem:indep}(d). Let $j=1$. The only vertex of column $c_1$ in $F\sm\{p,x\}$ is $q$, and its neighbours in $H(c)$ are $p$ and $p'$, so $\alpha_2=1+\alpha_{H(c)}(F\sm\{p,x,q,p'\})=1+\alpha_2'$. In the same way, the only vertex of column $c_1$ in $F\sm\{q,y\}$ is $p$, with neighbours $q$ and $q'$, so $\alpha_3=1+\alpha_{H(c)}(F\sm\{q,y,p,q'\})=1+\alpha_3'$. Let $j=s$. The only vertex of column $c_s$ in $F\sm\{p,x\}$ is $y$, with neighbours $x$ and $x'$, so $\alpha_2=1+\alpha_{H(c)}(F\sm\{p,x,y,x'\})=1+\alpha_2'$; and the only vertex of column $c_s$ in $F\sm\{q,y\}$ is $x$, with neighbours $y$ and $y'$, so $\alpha_3=1+\alpha_3'$.

Since the four numbers and the threshold all decrease by one, each of the four defining inequalities holds for $(c,F)$ and $\kappa$ if and only if it holds for $(c',F')$ and $\kappa-1$.
\end{proof}

\subsection{The exceptional faces}

\begin{proposition}\label{prop:exceptional}
Let $\sigma$ be an exceptional face. Then $\mu=0$, and there are $2r-1$ columns of $H$ such that $\sigma$ consists of exactly one vertex of each of these columns, and such that the other vertices of these columns alternate in colour from left to right.
\end{proposition}

\begin{proof}
\emph{Reduction.} We start with the pair $\big((1,\dots,L),V(H)\sm\sigma\big)$, which is exceptional for $k$ by Lemma~\ref{lem:Hc}(a). As long as the list has at least three columns and one of them is full, we remove a full column and lower the threshold by one. By Lemma~\ref{lem:removecol}, the pair $(c,F)$ at which this process stops is exceptional for its threshold $\kappa$. It satisfies $s-\kappa=L-k=r-1$, and $\alpha_1=\kappa$ and $\alpha_4=\kappa-1$ by Lemma~\ref{lem:Hc}(b).

\emph{We have $s\ge 3$.} Suppose that $s=2$. Then $\kappa=3-r$, and $r\le 2$ because $\kappa-1=\alpha_4\ge 0$. If $r=2$, then $\kappa=1$ and $\alpha_4=0$, so $F=\varnothing$ and $\alpha_1=0\ne\kappa$, a contradiction. If $r=1$, then $\mu=1$, so $x(c)$ and $p(c)$ have different colours; then $p(c)x(c)$ and $q(c)y(c)$ are edges of $H(c)$, so $H^\parallel(c)=H(c)$ and $\alpha_4=\alpha_1$, again a contradiction.

\emph{The shape of $H(c)[F]$.} Thus $s\ge 3$ and no column of $c$ is full in $F$. Every edge of $H(c)[F]$ joins two vertices of different colours in columns that follow each other in the list, so every component of $H(c)[F]$ is a path that runs through consecutive columns of the list, with one vertex in each and with alternating colours. At most one of $p(c)$ and $q(c)$ lies in $F$, so at most one of the pairs $p(c)x(c)$ and $q(c)y(c)$ has both ends in $F$. If neither had, then $\alpha_4=\alpha_1$. So exactly one of them has; call it $uw$, where $u\in\{p(c),q(c)\}$ lies in column $c_1$ and $w\in\{x(c),y(c)\}$ in column $c_s$. By Lemma~\ref{lem:Hc}(c), $H^\parallel(c)[F]=H(c)[F]+uw$. The number $\alpha_{H(c)}(F\sm\{u,w\})$ is one of $\alpha_2$ and $\alpha_3$, so it is at least $\kappa-1$.

\emph{A single path with an odd number of vertices.} Since $\alpha_4=\alpha_1-1$, every maximum independent set of $H(c)[F]$ contains $u$ and $w$, by Lemma~\ref{lem:indep}(c). Let $P_u$ and $P_w$ be the components of $H(c)[F]$ that contain $u$ and $w$. The vertex $u$ lies in the first column of the list, so it is an end vertex of the path $P_u$, and by Lemma~\ref{lem:indep}(a) it lies in every maximum independent set of $P_u$. By Lemma~\ref{lem:indep}(b), $P_u$ has an odd number of vertices, and so has $P_w$, by the same argument. If $P_u\ne P_w$, then deleting $u$ and $w$ lowers the independence numbers of both paths by one, so $\alpha_{H(c)}(F\sm\{u,w\})=\kappa-2$, a contradiction. Hence $P_u=P_w$ is a path from column $c_1$ to column $c_s$. It has a vertex in each of the $s$ columns, and $F$ has at most one vertex in each column, because no column is full. So $F$ is the vertex set of this path, and $s=|F|$ is odd. Then $\kappa=\alpha_1=(s+1)/2$, and $s-\kappa=r-1$ gives $s=2r-1$. The two ends $u$ and $w$ of a path with alternating colours and an odd number of vertices have the same colour. By the definition of $x(c)$ and $y(c)$, this means that $\mu=0$.

\emph{Conclusion.} The reduction removed exactly the columns that are full in $V(H)\sm\sigma$. So $\sigma$ has no vertex in these columns and exactly one vertex in each of the $2r-1$ remaining columns, and the other vertices of the remaining columns form the path $F$, whose colours alternate.
\end{proof}

\begin{proposition}\label{prop:exceptional2}
\begin{enumerate}
\item If $\mu=1$, then $\cP=\cD$.
\item If $\mu=0$, the exceptional faces are exactly the sets described in Proposition~\ref{prop:exceptional}. There are $2\binom{n-1}{2r-1}$ of them, each has dimension $2r-2$, and all their proper faces lie in $\cD$.
\end{enumerate}
\end{proposition}

\begin{proof}
(a) This follows from Proposition~\ref{prop:exceptional} and Lemma~\ref{lem:Dsub}.

(b) Let $\mu=0$, so that $r\ge 2$. Let $d_1<\dots<d_{2r-1}$ be columns of $H$, and let $\sigma$ consist of one vertex of each column $d_i$, chosen so that the other vertices $w_1,\dots,w_{2r-1}$ of these columns alternate in colour. Put $F=V(H)\sm\sigma$. We remove the $L-2r+1$ columns that are full in $F$ one at a time; every list to which Lemma~\ref{lem:removecol} is applied has at least $2r\ge 4$ columns. By Lemmas~\ref{lem:Hc}(a) and~\ref{lem:removecol}, $\sigma$ is exceptional if and only if the pair $(d,F_d)$ is exceptional for $r$, where $d=(d_1,\dots,d_{2r-1})$ and $F_d=\{w_1,\dots,w_{2r-1}\}$. The graph $H(d)[F_d]$ is the path $w_1w_2\cdots w_{2r-1}$.

Suppose first that $w_1=p(d)$. The vertex $w_{2r-1}$ has the colour of $w_1$, so $w_{2r-1}=x(d)$ because $\mu=0$, and $q(d),y(d)\notin F_d$. By Lemma~\ref{lem:indep}(a), $\alpha_1=r$; further $\alpha_2=r-1$, since a path with $2r-3$ vertices remains; $\alpha_3=\alpha_1=r$; and $\alpha_4=r-1$, since the edge $p(d)x(d)$ closes the path to a cycle with $2r-1\ge 3$ vertices. So the pair is exceptional for $r$. If $w_1=q(d)$, then $w_{2r-1}=y(d)$, and in the same way $\alpha_1=\alpha_2=r$ and $\alpha_3=\alpha_4=r-1$. Together with Proposition~\ref{prop:exceptional} this proves the first claim.

A set $\sigma$ of this kind is determined by the set $\{d_1,\dots,d_{2r-1}\}$ and the colour of $w_1$, which gives $2\binom{L}{2r-1}$ different sets with $2r-1$ elements. A proper face of an exceptional face lies in $\cP$ and has fewer than $2r-1$ elements, so it is not exceptional and lies in $\cD$.
\end{proof}

\begin{proposition}\label{prop:P}
Assume that Theorem~\ref{thm:total} holds for ladders with $n-1$ columns. Then
\[
\cP\simeq\bigvee_{b_0(n-1,\,r-1)}S^{2r-2}\quad\text{if } \mu=1,\qquad\text{and}\qquad\cP\simeq\bigvee_{b_1(n-1,\,r-1)+2\binom{n-1}{2r-1}}S^{2r-2}\quad\text{if } \mu=0.
\]
\end{proposition}

\begin{proof}
By Lemma~\ref{lem:H}(c), $\Gpar$ is isomorphic to $\G t{n-1}$ and has parameter $1-\mu$. If $\mu=1$, then $1\le k\le n-1$; if $\mu=0$, then $1\le k\le(n-1)-1$. In both cases $k$ is admissible for $\Gpar$, and $(n-1)-k=r-1$, so $\cD=\Tot_k(\Gpar)\simeq\bigvee_{b_{1-\mu}(n-1,r-1)}S^{2r-2}$. If $\mu=1$, then $\cP=\cD$ by Proposition~\ref{prop:exceptional2}(a). If $\mu=0$, then by Proposition~\ref{prop:exceptional2}(b) the complex $\cP$ is obtained from $\cD$ by adding $2\binom{n-1}{2r-1}$ simplices of dimension $2r-2\ge 2$ whose proper faces lie in $\cD$, and Lemma~\ref{lem:homotopy}(g) applies.
\end{proof}

\section{Proof of the main results}\label{sec:proof}

\begin{lemma}\label{lem:recursion}
For $\nu\in\{0,1\}$, $m\ge 2$ and $r\ge 1$,
\[
b_\nu(m,r)=b_\nu(m-1,r)+b_{1-\nu}(m-1,r-1)+2[\nu=0]\binom{m-1}{2r-1},
\]
where $[\nu=0]$ is $1$ if $\nu=0$ and $0$ if $\nu=1$.
\end{lemma}

\begin{proof}
Let $E_\nu(m,r)$ be the sum of the binomial coefficients $\binom mj$ with $0\le j\le 2r-\nu$ and $j\equiv\nu$ modulo $2$, and let $S(m,r)=\sum_{j=0}^r\binom mj$, so that $b_\nu=2E_\nu-S$. By Pascal's rule, $S(m,r)=S(m-1,r)+S(m-1,r-1)$ and $E_\nu(m,r)=E_\nu(m-1,r)+T$, where $T$ is the sum of the $\binom{m-1}i$ with $0\le i\le 2r-1-\nu$ and $i\equiv 1-\nu$. If $\nu=1$, then $T=E_0(m-1,r-1)$. If $\nu=0$, then $T$ is the sum over the odd $i\le 2r-1$, so $T=E_1(m-1,r-1)+\binom{m-1}{2r-1}$.
\end{proof}

\begin{proof}[Proof of Theorem~\textup{\ref{thm:total}}]
The value of $\alpha(\G tn)$ is given by Lemma~\ref{lem:alpha}; in particular $\Tot_k(\G tn)$ is void for $k>n-\mu$. We determine the homotopy types by induction on $n$. For $n=2$ the admissible values are $k\in\{1,2\}$ if $\mu=0$ and $k=1$ if $\mu=1$, and these are covered by Lemma~\ref{lem:base}(a) and~(b). Let $n\ge 3$, and assume the theorem for ladders with $n-1$ columns. By Lemma~\ref{lem:base}, we may assume that $k$ is as in Section~\ref{sec:setting}. By Proposition~\ref{prop:P} and Lemma~\ref{lem:homotopy}(h), $\Sigma\cP$ is a wedge of spheres of dimension $2r-1$, and $\Sigma^2\cP$ is a wedge of equally many spheres of dimension $2r$. Hence Corollary~\ref{cor:split} applies, and with Proposition~\ref{prop:Q}(d) we get
\[
\Tot_k(G)\simeq\Tot_{k-1}(\Gx)\vee\Sigma^2\cP\simeq\bigvee_{N}S^{2r},
\]
where
\[
N=b_\mu(n-1,r)+b_{1-\mu}(n-1,r-1)+2[\mu=0]\binom{n-1}{2r-1}.
\]
By Lemma~\ref{lem:recursion}, $N=b_\mu(n,r)$.

It remains to show that $b_\mu(n,n-k)\ge 1$, and we use induction on $n$ again. If $k=1$, or if $\mu=0$ and $k\in\{n-1,n\}$, then $b_\mu(n,n-k)$ is $1$, $(n-1)^2$ or $1$ by Lemma~\ref{lem:base}, which is positive because $n\ge 2$. Otherwise $n\ge 3$ and $k$ is as in Section~\ref{sec:setting}. By Lemma~\ref{lem:recursion},
\[
b_\mu(n,r)=b_\mu(n-1,r)+b_{1-\mu}(n-1,r-1)+2[\mu=0]\binom{n-1}{2r-1}\ \ge\ b_\mu(n-1,r),
\]
because $b_{1-\mu}(n-1,r-1)$ is the rank of $\Hr_{2r-2}(\Tot_k(\Gpar))$, as we saw in the proof of Proposition~\ref{prop:P}, and so it is not negative. Since $1\le k-1\le(n-1)-\mu$ and $(n-1)-(k-1)=r$, we have $b_\mu(n-1,r)\ge 1$ by induction.
\end{proof}

\begin{proof}[Proof of Corollary~\textup{\ref{cor:notCM}}]
Let $K=\Tot_k(\G tn)$ with $2\le k\le n-\mu$, and let $\mathbb F$ be a field. The complex $K$ has dimension $2n-k-1$. By Theorem~\ref{thm:total}, $\Hr_{2n-2k}(K;\mathbb F)\cong\mathbb F^{b}$ with $b=b_\mu(n,n-k)\ge 1$, and $2n-2k<2n-k-1$ because $k\ge 2$. By Reisner's criterion~\cite{Reisner}, applied to the empty face, a complex that is Cohen--Macaulay over $\mathbb F$ has vanishing reduced homology over $\mathbb F$ below its dimension. So $K$ is not Cohen--Macaulay over $\mathbb F$. Since a pure shellable complex is Cohen--Macaulay over every field~\cite{Bjorner}, $K$ is not shellable.
\end{proof}

\begin{remark}\label{rem:b0b1}
With the notation of the proof of Lemma~\ref{lem:recursion},
\[
b_0(n,r)-b_1(n,r)=2\big(E_0(n,r)-E_1(n,r)\big)=2\sum_{j=0}^{2r}(-1)^j\binom nj=2\binom{n-1}{2r}.
\]
So for $k\le n-1$ the bipartite ladder with $n$ columns has exactly $2\binom{n-1}{2n-2k}$ more spheres in $\Tot_k$ than the other one. This number is zero if and only if $2n-2k\ge n$, that is, if and only if $k\le n/2$.
\end{remark}

\begin{remark}\label{rem:both}
The induction step for $\G tn$ uses the theorem for both ladders with $n-1$ columns: for $\G{1-t}{n-1}$ through the complex $\cQ$, and for $\G t{n-1}$ through the complex $\cD$. So the method does not prove the statements for circular ladders and for M\"obius ladders separately. The exceptional faces appear exactly when $\G tn$ is bipartite. They come from the paths in $H$ with alternating colours that a seam edge closes into an odd cycle.
\end{remark}

\section{Further remarks}\label{sec:final}

\subsection{Computations}

Theorem~\ref{thm:total} was checked by computer, independently of the proof. For all ladders $\G tn$ with $2\le n\le 8$, both values of $t$ and all $k$, the reduced homology of $\Tot_k(\G tn)$ over $\mathbb F_2$ and over $\mathbb F_3$ is concentrated in degree $2n-2k$ and has dimension $b_\mu(n,n-k)$ for $1\le k\le n-\mu$, and $\Tot_{n-\mu+1}(\G tn)$ is void. The program is included as an ancillary file with the arXiv version of this paper.

\subsection{Other prisms}

The first step of the proof, writing $\Tot_k(G)$ as the union of the closed stars of the vertices of a column, uses only that the column is a clique: an independent set misses all vertices of a clique except at most one. This applies, for instance, to the products $C_n\square K_m$, whose total $2$-cut complexes were determined by Chauhan, Shukla and Vinayak~\cite[Theorem~1.5]{CSV-tot}. For $m\ge 3$ there are $m$ stars instead of two, and their intersections are no longer described by a single grid.

\begin{question}
What are the homotopy types of $\Tot_k(C_n\square K_m)$ for $m\ge 3$ and $k\ge 3$, and of $\Tot_k(C_n\square P_m)$ for $m\ge 3$?
\end{question}

\noindent {\bf Acknowledgement:}  The authors also acknowledge that the free version of ChatGPT was used only for grammatical corrections for the manuscript.

\smallskip

\noindent {\bf Data availability:} The authors declare that all data supporting the findings of this study are available within the article.

\smallskip

\noindent {\bf Declarations}

\noindent {\bf Conflict of interest:} No potential conflict of interest was reported by the authors.

\end{document}